\documentclass[11pt,oneside]{amsart}
\usepackage{amsmath,amssymb,amscd,amsthm,mathtools}
\usepackage[hidelinks]{hyperref}

\numberwithin{equation}{section}
\theoremstyle{definition}
\newtheorem{defn}{Definition}[section]

\theoremstyle{plain}
\newtheorem{thm}[defn]{Theorem}

\newtheorem{lem}[defn]{Lemma}

\theoremstyle{remark}
\newtheorem{rem}[defn]{Remark}
\newtheorem*{rem*}{Remark}

\usepackage[top=30truemm,bottom=25truemm,left=35truemm,right=35truemm]{geometry}
\newcommand{\q}{\quad}
\newcommand{\qq}{\qquad}

\newcommand{\D}{\displaystyle}

\newcommand{\C}{\mathbb{C}}
\newcommand{\N}{\mathbb{N}}
\newcommand{\R}{\mathbb{R}}
\newcommand{\T}{\mathbb{T}}

\newcommand{\set}[1]{\left\{ #1  \right\}}
\renewcommand{\Re}{\mathrm{Re}}

\newcommand{\CnI}{C^{(n)}(I)}
\newcommand{\Cnp}{C^{(n)}_p}
\newcommand{\CnIP}{C^{(n)}(I)^+}
\newcommand{\A}{A}
\newcommand{\Ap}{A^+}
\newcommand{\Ao}{A_1}
\newcommand{\At}{A_2}
\newcommand{\Ai}{A_i}
\newcommand{\Aip}{\Ai^+}
\newcommand{\Aop}{\Ao^+}
\newcommand{\Atp}{\At^+}
\newcommand{\AR}{A_\R}
\newcommand{\Bp}{B^+}
\newcommand{\B}{B}
\newcommand{\Bo}{B_1}
\newcommand{\Bt}{B_2}
\newcommand{\Bi}{B_i}

\newcommand{\Bip}{\Bi^+}
\newcommand{\BR}{\B_\R}
\newcommand{\CmqIo}{C^{(m)}_q(\Io)}
\newcommand{\CkrIt}{C^{(k)}_r(\It)}

\newcommand{\CnIR}{C^{(n)}(\I)_{\R}}
\newcommand{\Do}{D_1}
\newcommand{\Dt}{D_2}
\newcommand{\Vo}{V_1}
\newcommand{\Vt}{V_2}
\newcommand{\Vn}{V}

\newcommand{\Vnp}[1]{\Vert#1\Vert_{\langle\Cnp\rangle}}
\newcommand{\VA}[1]{\Vert#1\Vert_{\langle\A\rangle}}
\newcommand{\VBo}[1]{\Vert#1\Vert_{\langle\Bo\rangle}}
\newcommand{\VBt}[1]{\Vert#1\Vert_{\langle\Bt\rangle}}
\newcommand{\VBi}[1]{\Vert#1\Vert_{\langle\Bi\rangle}}
\newcommand{\VB}[1]{\Vert#1\Vert_{\langle\B\rangle}}
\newcommand{\VAo}[1]{\Vert#1\Vert_{\langle\Ao\rangle}}
\newcommand{\VAt}[1]{\Vert#1\Vert_{\langle\At\rangle}}
\newcommand{\VAi}[1]{\Vert#1\Vert_{\langle\Ai\rangle}}
\newcommand{\VBp}[1]{\Vert#1\Vert_{\langle\B\rangle}^p}
\newcommand{\VBoq}[1]{\VBo{#1}^q}

\newcommand{\Vinf}[1]{\Vert#1\Vert_\I}
\newcommand{\Vinfp}[1]{\Vinf{#1}^p}
\newcommand{\VNp}[1]{\Vert#1\Vert_{\Nn}}
\newcommand{\VNpp}[1]{\Vert#1\Vert_{\Nn}^p}
\newcommand{\VNq}[1]{\Vert#1\Vert_{\Nm}}
\newcommand{\VNqq}[1]{\Vert#1\Vert_{\Nm}^q}
\newcommand{\Vinfq}[1]{\Vert#1\Vert_{\Io}^q}

\newcommand{\VIo}[1]{\Vert#1\Vert_{\Io}}
\newcommand{\VIt}[1]{\Vert#1\Vert_{\It}}
\newcommand{\VIi}[1]{\Vert#1\Vert_{\Ii}}

\newcommand{\SPA}{S(\A^+)}
\newcommand{\SPCmqIo}{S(\CmqIo^+)}
\newcommand{\SPCkrIt}{S(\CkrIt^+)}

\newcommand{\SzBp}{S_0(\Bp)}

\newcommand{\SzBop}{S_0(\Bo^+)}
\newcommand{\SzBtp}{S_0(\Bt^+)}
\newcommand{\SzBip}{S_0(\Bi^+)}
\newcommand{\SBopIo}{\SBop|_{\Io}}
\newcommand{\SBtpIt}{\SBtp|_{\It}}
\newcommand{\SBipIi}{\SBip|_{\Ii}}
\newcommand{\SAip}{S(\Ai^+)}
\newcommand{\SBp}{S(\B^+)}
\newcommand{\SBip}{S(\Bi^+)}
\newcommand{\SBop}{S(\Bo^+)}
\newcommand{\SBtp}{S(\Bt^+)}
\newcommand{\SAop}{S(\Aop)}
\newcommand{\SAtp}{S(\Atp)}

\newcommand{\X}{X}
\newcommand{\Xn}{X}

\newcommand{\Xo}{X_1}
\newcommand{\Xt}{X_2}

\newcommand{\Nn}{N}
\newcommand{\Nm}{N_1}
\newcommand{\Nk}{N_2}

\newcommand{\I}{I}
\newcommand{\Io}{I_1}
\newcommand{\It}{I_2}
\newcommand{\Ii}{I_i}

\newcommand{\CZRIo}{C(\Io)_{\R}}
\newcommand{\CZRIt}{C(\It)_{\R}}
\newcommand{\CZRIi}{C(\Ii)_{\R}}
\newcommand{\CZRPIi}{C(\Ii)^+}

\newcommand{\one}{\mathbf{1}}
\newcommand{\Jo}{J_1}
\newcommand{\Jt}{J_2}
\newcommand{\Ji}{J_i}

\newcommand{\Jop}{J_{1}^+}
\newcommand{\Jtp}{J_{2}^+}

\newcommand{\Jti}{\Jt^{-1}}

\newcommand{\norm}[1]{\left\lVert #1\right\rVert}
\DeclareMathOperator{\diam}{diam}

\DeclareMathOperator{\supp}{supp}

\newcommand{\TT}{\widetilde{T}}
\newcommand{\del}{\Delta}
\newcommand{\deli}{\del^{-1}}

\newcommand{\si}{\sigma}

\newcommand{\vp}{\varphi}

\newcommand{\tPhi}{\widetilde{\Phi}}
\newcommand{\Gam}{\Gamma}

\author[M.R.~Lin]{Min-Ruei Lin}
\address[M.R.~Lin]
{Department of Applied Mathematics,
National Sun Yat-sen University,
Kaohsiung 80424, Taiwan,
and
Graduate School of Science and Technology,
Niigata University, Niigata 950-2181, Japan}
\email{m082030021@student.nsysu.edu.tw}

\author[T.~Iwaya]{Takehiro Iwaya}
\address[T.~Iwaya]
{Graduate School of Science and Technology,
Niigata University,
Niigata 950-2181, Japan}
\email{f25a049e@mail.cc.niigata-u.ac.jp}

\author[T.~Miura]{Takeshi Miura}
\address[T.~Miura]
{Department of Mathematics,
Faculty of Science,
Niigata University,
Niigata 950-2181, Japan}
\email{miura.math.sc@niigata-u.ac.jp}

\title[Isometries between positive unit spheres]
{Surjective isometries between positive unit spheres
of spaces of differentiable functions}

\hypersetup{
  pdftitle={Surjective isometries between positive unit spheres of spaces of differentiable functions},
  pdfauthor={Min-Ruei Lin, Takehiro Iwaya, Takeshi Miura}
}

\begin{document}

\keywords{Positive unit sphere, surjective isometry,
spaces of differentiable functions, isometric order isomorphism,
phase-isometry}
\subjclass[2020]{Primary 46B04; Secondary 46B40, 46E15}

\begin{abstract}
Let $I$ be a nondegenerate compact interval, $t_0\in I$,
$n$ a positive integer and $1\leq p\leq\infty$.
For $f\in C^{(n)}(I)$, we define
\[
\|f\|=
\begin{cases}
\displaystyle
\biggl(\sum_{j=0}^{n-1}|f^{(j)}(t_0)|^p
+\|f^{(n)}\|_\infty^p\biggr)^{1/p},
&1\leq p<\infty,\\[4mm]
\displaystyle
\max\biggl\{\max_{0\leq j\leq n-1}|f^{(j)}(t_0)|,
\|f^{(n)}\|_\infty\biggr\},
&p=\infty.
\end{cases}
\]
Positivity means that $f^{(j)}(t_0)\geq0$ for $0\leq j\leq n-1$
and $f^{(n)}\geq0$ on $I$.
We prove that the positive unit spheres of two such spaces
are isometric if and only if their orders of differentiation
and their norm exponents agree.
Every surjective isometry extends uniquely to a complex-linear
isometric order isomorphism determined by a permutation
of the lower-order derivatives at the base point
and a homeomorphism between the intervals.
For finite $p$, we show that a positive unit vector $f$
satisfies $f^{(n)}=0$ on $I$
if and only if the set of positive unit
vectors at distance $2^{1/p}$ from $f$ is noncompact.
As an application, we show that several notions of
phase-isometry and min-phase-isometry coincide with isometry
for surjective maps between these positive unit spheres.
\end{abstract}

\maketitle

\section{Introduction}

Peralta \cite[Problem~1.1]{pera} asked whether every surjective
isometry between the positive unit spheres of two $C^*$-algebras
extends to a surjective complex-linear isometry between the algebras.
Leung, Ng and Wong \cite{leun} considered this variant of
Tingley's problem in the more general setting of ordered Banach spaces.
They obtained affirmative results for $L^p$-spaces
and for spaces of continuous functions on compact Hausdorff spaces.
Ezumi, Lin and Miura \cite{ezum} extended the latter result
to spaces of continuous functions vanishing at infinity
on locally compact Hausdorff spaces.

Enami, Hirota, Koshimizu and Lin \cite{enam}
studied this problem for the spaces
of continuously differentiable functions
and Lipschitz continuous functions on $[0,1]$.
In particular, they obtained an extension theorem
for surjective isometries on the positive
unit sphere of $C^{(1)}([0,1])$
endowed with the norm
\[
\|f\|=
\begin{cases}
\bigl(|f(0)|^p+\|f'\|_\infty^p\bigr)^{1/p},
&1\leq p<\infty,\\[1mm]
\max\{|f(0)|,\|f'\|_\infty\},
&p=\infty.
\end{cases}
\]
Here positivity means that $f(0)\geq0$ and $f'\geq0$ on $[0,1]$.
In \cite[Subsection~4.2]{enam}, the authors asked whether
an analogous result holds for $C^{(n)}([0,1])$.
For finite $p$, their argument singles out the point $(1,0)$
in the positive unit sphere of $\R\oplus_p C([0,1])_{\R}$,
where the subscript $\R$ denotes the subspace of real-valued functions.
As they observed, the decomposition
\[
C^{(n)}([0,1])_{\R}
\cong \R\oplus_p C^{(n-1)}([0,1])_{\R}
\]
does not allow a direct application of their method for $n\geq2$.
Indeed, their argument requires the positive closed unit ball
of the second summand to have diameter one.
The constant function $1$ and the function $t\mapsto t$
belong to this ball and are at distance $2^{1/p}>1$.

In Theorem~\ref{maintheorem}, we answer the question for
$C^{(n)}([0,1])$ affirmatively.
We allow the two spaces to have different underlying intervals
and arbitrary base points.
We also allow the orders of differentiation and the norm exponents
to differ at the outset.
The existence of a surjective isometry forces both parameters
to agree. Moreover, every such isometry extends uniquely to
a complex-linear isometric order isomorphism whose explicit form
is determined by a permutation and a homeomorphism.

Our approach is based on the fact that
the space $C^{(n)}(I)$, endowed with the norm
considered in this paper, can be identified
with the direct sum
$\ell_p^n\oplus_p C(I)$,
where $C(I)$ is endowed with the supremum norm.
We realize this direct sum as a space
of continuous functions on the disjoint union
$X=\{0,\dots,n-1\}\sqcup I$
with a norm that combines the $\ell^p$-norm on the isolated points
and the supremum norm on the interval.
In this representation, the values of the
lower-order derivatives at the base point
correspond to the values at the isolated points
of $X$, while the highest-order derivative
corresponds to the restriction to $I$.

The diameter of the positive unit sphere determines $p$.
For finite $p$, the main difficulty is to identify,
from distances alone, all positive unit vectors
supported on the isolated points of $X$.
For a positive unit vector $u$, let $D(u)$ consist of all
positive unit vectors at distance $2^{1/p}$ from $u$.
If $u$ is nonzero somewhere on $I$, every member of $D(u)$
is supported on the isolated points where $u$ vanishes.
Thus $D(u)$ is either empty or a nonempty compact set.
If $u$ vanishes identically on $I$, then $D(u)$ contains
every positive unit vector supported on $I$ and is noncompact.
Among the positive unit vectors that vanish on $I$,
the characteristic functions of the singletons $\{j\}$,
$0\leq j\leq n-1$, form the unique set of largest cardinality
whose distinct members are at distance $2^{1/p}$ from one another.
Its cardinality determines $n$.

Distances to these characteristic functions determine
the values at all the isolated points.
In the $p$th power of the distance between two vectors,
the contributions of the isolated points are therefore known.
Subtracting them yields the $p$th power of the supremum distance
between the restrictions to the interval.
This gives a surjective isometry between the positive closed unit
balls of the continuous function spaces on the two intervals.
Mankiewicz's theorem and the real Banach--Stone theorem
yield the required homeomorphism.
For $p=\infty$, the norm on $C(X)$ is the supremum norm,
and the representation follows directly from \cite{leun,ezum}.

As an application, we consider phase-isometries and
min-phase-isometries associated with subsets of the unit circle
containing $1$. For surjections between the positive unit spheres
studied here, all these conditions are equivalent to isometry
(Theorem~\ref{thm:equivalence}).

\section{Setting and preliminary representation}

Let $I\subset\R$ be a
nondegenerate compact interval,
let $t_0\in I$, and let $n\in\N=\{1,2,\ldots\}$.
We denote by $\CnI$ the complex vector space
of $n$-times continuously differentiable
functions on $I$, and by $\CnIR$
its real subspace consisting of all
real-valued functions.
Define the positive
cone of $\CnI$ as
\[
\CnIP
=\set{f\in\CnIR:f^{(j)}(t_0)\geq0\q(0\leq j\leq n-1),\,f^{(n)}\geq0\text{ pointwise}}.
\]
The induced order on $\CnI$ is given by
$f\geq_{C^{(n)}}g$ if $f-g\in\CnIP$.
It differs from the pointwise order.
For instance, if $t_0$ is not the left endpoint,
then $f(t)=t-t_0$ belongs to $\CnIP$
although $f(t)<0$ for $t<t_0$.
We show below that $\CnIP$ generates $\CnIR$.

For a continuous function $u$ on $\I$,
we write
\[
\Vinf{u}=\sup_{x\in\I}|u(x)|.
\]
For $1\leq p\leq\infty$,
let $C^{(n)}_p(I)$
denote the ordered space $\CnI$
endowed with the norm
\[
\Vnp{f}=
\begin{cases}
\D\Biggl(\sum_{j=0}^{n-1}|f^{(j)}(t_0)|^p+\Vinf{f^{(n)}}^p\Biggr)^{1/p},
&1\leq p<\infty,\\[5mm]
\D\max\set{\max_{0\leq j\leq n-1}|f^{(j)}(t_0)|,\Vinf{f^{(n)}}},
&p=\infty
\end{cases}
\qquad(f\in\CnI).
\]
We denote its positive cone by $C^{(n)}_p(I)^+$.
The base point $t_0$ is implicit in this notation.
Completeness follows from Lemma~\ref{JNinverse} below.
A complex-linear bijection between complex ordered spaces
is called an \textit{order isomorphism} if both the map
and its inverse preserve positivity.
The positive part of the unit sphere of
$C^{(n)}_p(I)$ is written as
\[
S(C^{(n)}_p(I)^+)
=\set{f\in C^{(n)}_p(I)^+:\Vnp{f}=1},
\]
and we call it the positive unit sphere of $C^{(n)}_p(I)$.

The following theorem is
the main result of this paper.

\begin{thm}\label{maintheorem}
Let $\Io,\It\subset\R$ be
nondegenerate compact intervals
with $t_1\in\Io$ and $t_2\in\It$.
Let $m,k\in\N$, $q,r\in[1,\infty]$,
and let $T\colon\SPCmqIo\to\SPCkrIt$
be a surjective isometry.
Then $m=k$ and $q=r$, and there exists a unique
complex-linear isometric order isomorphism
$\TT\colon\CmqIo\to\CkrIt$
such that
$\TT=T$ on $\SPCmqIo$.

Moreover,
there exist a permutation
$\si\colon\set{0,\dots,m-1}\to\set{0,\dots,m-1}$
and a homeomorphism
$\tau\colon\It\to\Io$
such that
\[
\TT(f)(t)=\sum_{j=0}^{m-1}\frac{f^{(\si(j))}(t_1)}{j!}\,(t-t_2)^j
+\int_{t_2}^t\frac{(t-s)^{m-1}}{(m-1)!}\,f^{(m)}(\tau(s))\,ds
\]
for all $f\in\CmqIo$ and $t\in\It$.
\end{thm}

Let $n\in\N$ and $p\in[1,\infty]$ be fixed.
Let $I$ be a nondegenerate compact interval in $\R$
with $t_0\in I$.
We write $\A$ for $C^{(n)}_p(I)$
with norm $\VA{\cdot}=\Vnp{\cdot}$.
Put
\[
\Nn=\set{0,\dots,n-1},\qq
\Xn=\Nn\sqcup I.
\]
Here $\Nn$ has the discrete topology and $\Xn$ is the
topological disjoint union, so that $\Xn$ is compact Hausdorff.
We write $C(\Xn)$ for the complex vector space of continuous
complex-valued functions on $\Xn$.
For $u\in C(\Xn)$, we write $\Vinf{u}$ for the supremum norm
of its restriction to $I$.
For $1\leq p<\infty$, put
\[
\VNp{u}=\Bigg(\sum_{j\in \Nn}|u(j)|^p\Bigg)^{1/p}
\qq(u\in C(\Xn)).
\]
Thus $\VNp{u}$ is the usual $\ell^p$-norm
of the restriction of $u$ to $\Nn$.
Let $\B$ be the space $C(\Xn)$
endowed with the norm
\begin{equation}\label{eq:Vp}
\VB{u}=
\begin{cases}
\big(\VNpp{u}+\Vinfp{u}\big)^{1/p}
&1\leq p<\infty,\\[1mm]
\D\max_{x\in \Xn}|u(x)|
&p=\infty
\end{cases}
\qq(u\in C(\Xn)).
\end{equation}
This norm is equivalent to the supremum norm on $C(\Xn)$,
so $\B$ is complete.
Define the positive cone of $\B$ by
\[
\Bp=\set{u\in\B:u(x)\geq0\q(x\in \Xn)}.
\]
The unit sphere of $\Bp$ is denoted by
$\SBp$. That is,
\[
\SBp=\set{u\in\Bp:\VB{u}=1}.
\]
Define $J:\A\to\B$ by
\begin{equation}\label{eq:J}
J(f)(x)=
\begin{cases}
f^{(j)}(t_0)&x=j\in\Nn,\\[1mm]
f^{(n)}(x)&x\in I,
\end{cases}
\qq(f\in\A).
\end{equation}

\begin{lem}\label{JNinverse}
The map $J$ is a complex-linear isometric
order isomorphism from $\A$
onto $\B$. Its inverse is given by
\[
J^{-1}(u)(t)
=\sum_{j=0}^{n-1}
\frac{u(j)}{j!}(t-t_0)^j
+\int_{t_0}^t
\frac{(t-s)^{n-1}}{(n-1)!}u(s)\,ds
\]
for all $u\in\B$ and $t\in I$.
\end{lem}

\begin{proof}
The map $J$ is complex-linear. By \eqref{eq:Vp} and \eqref{eq:J},
\[
\VB{J(f)}^p=\sum_{j\in\Nn}|f^{(j)}(t_0)|^p
+\Vinfp{f^{(n)}}=\VA{f}^p
\quad(1\leq p<\infty).
\]
For $p=\infty$, the maximum of $|J(f)|$ on $\Xn$ is $\VA{f}$.
Thus $J$ is an isometry.

To prove surjectivity, let $u\in\B$.
Put
\[
h(t)=
\sum_{j=0}^{n-1}\frac{u(j)}{j!}\,(t-t_0)^j
+\int_{t_0}^t\frac{(t-s)^{n-1}}{(n-1)!}\,u(s)\,ds
\qq(t\in I).
\]
Repeated differentiation gives, for $0\leq\ell\leq n-1$,
\[
h^{(\ell)}(t)=
\sum_{j=\ell}^{n-1}\frac{u(j)}{(j-\ell)!}(t-t_0)^{j-\ell}
+\int_{t_0}^t\frac{(t-s)^{n-1-\ell}}{(n-1-\ell)!}\,u(s)\,ds.
\]
Indeed, the boundary term vanishes at each step
until the exponent of $t-s$ reaches zero.
Thus $h^{(\ell)}(t_0)=u(\ell)$ for $\ell\in\Nn$ and
\[
h^{(n-1)}(t)=u(n-1)+\int_{t_0}^t u(s)\,ds.
\]
The fundamental theorem of calculus gives $h^{(n)}=u|_I$.
Thus $h\in\A$ and $J(h)=u$, proving surjectivity
and the stated formula for $J^{-1}$.

If $f\in\Ap$, then $J(f)\in\Bp$ by definition.
Conversely, if $u\in\Bp$, the inverse formula shows that
$h=J^{-1}(u)$ is real-valued, and the derivative identities
above give $h\in\Ap$.
Thus $J(\Ap)=\Bp$, and hence $J$ is an order isomorphism.
\end{proof}

We denote by $\AR$ and $\BR$
the real subspaces of $\A$ and $\B$,
respectively, consisting of all
real-valued functions.
By the formulas for $J$ and $J^{-1}$, we have
$J(\AR)=\BR$.
Since $\BR=\Bp-\Bp$ and $J(\Ap)=\Bp$,
we obtain
\[
\AR=J^{-1}(\BR)=J^{-1}(\Bp-\Bp)=\Ap-\Ap.
\]
Thus the positive cone $\Ap$
generates $\AR$.
Moreover, since
$\A=\AR+i\AR$,
the complex linear span of $\Ap$
coincides with $\A$.

\begin{lem}\label{JNimage}
We have
\[
J(\SPA)=\SBp.
\]
\end{lem}

\begin{proof}
By Lemma~\ref{JNinverse}, $J$ maps $\Ap$ onto $\Bp$
and preserves the norm, so it maps $\SPA$ onto $\SBp$.
\end{proof}

For simplicity in notation, put
\[
J^+=J|_{\SPA}.
\]
By Lemmas~\ref{JNinverse} and \ref{JNimage},
the map
$J^+\colon\SPA\to\SBp$
is a surjective isometry.

The map $J^+$ allows us to work on $\SBp$.
Our first task is to recognize, from distances alone,
the elements of $\SBp$ that vanish on $I$.

\section{Diametral geometry of the positive unit sphere}\label{sec:geometry}

In this section, we investigate
the geometric properties of
the positive unit sphere $\SBp$.
We first determine its diameter
for every $1\leq p\leq\infty$.
We then characterize certain subsets
of $\SBp$ in terms of its metric structure
in the case $1\leq p<\infty$.

\begin{lem}\label{disjointsupport}
Suppose that $1\leq p<\infty$.
Let $u,v\in\Bp$.
Then
\begin{align*}
\VNpp{u-v}
&\leq\VNpp{u}+\VNpp{v},\\
\Vinfp{u-v}
&\leq\max\set{\Vinfp{u},\Vinfp{v}}
\leq\Vinfp{u}+\Vinfp{v}.
\end{align*}
Moreover, equality holds in the first inequality
if and only if $uv=0$ on $\Nn$.
\end{lem}

\begin{proof}
Since $u,v\geq0$, we have
\[
|u(x)-v(x)|^p
\leq\max\set{u(x)^p,v(x)^p}
\leq u(x)^p+v(x)^p
\]
for every $x\in\Xn$.
Here $|u(x)-v(x)|^p=u(x)^p+v(x)^p$
if and only if $u(x)v(x)=0$.
Summing over $x\in\Nn$ gives
the first inequality.
Since each summand on the left is bounded above
by the corresponding summand on the right,
equality holds if and only if
$u(x)v(x)=0$ for every $x\in\Nn$.

Taking the supremum over $x\in I$ gives
\[
\Vinfp{u-v}
\leq\max\set{\Vinfp{u},\Vinfp{v}}
\leq\Vinfp{u}+\Vinfp{v},
\]
as desired.
\end{proof}

Throughout this paper, we use the convention
that $1/\infty=0$.

For each $j\in\Nn$, let $e_j$ be
the characteristic function of $\set{j}$.
More explicitly,
\[
e_j(x)=
\begin{cases}
1&x=j\in\Nn,\\[1mm]
0&x\in(\Nn\setminus\set{j})\cup I.
\end{cases}
\]
Since $j$ is an isolated point in $\Xn$,
we have $e_j\in\SBp$ for every
$j\in\Nn$ and $1\leq p\leq\infty$.
For distinct $j,\ell\in\Nn$, the norm of $e_j-e_\ell$
is $2^{1/p}$ for finite $p$ and $1$ for $p=\infty$.
Thus, with the above convention,
\[
\VB{e_j-e_\ell}=2^{1/p}
\qq(j,\ell\in\Nn,\,j\neq\ell).
\]

\begin{lem}\label{diam}
For every $1\leq p\leq\infty$, we have
\[
\diam(\SBp)=2^{1/p}.
\]
\end{lem}

\begin{proof}
Let $u,v\in\SBp$.
Then $\VB{u}=1=\VB{v}$ by definition.

First, suppose that $1\leq p<\infty$.
Lemma~\ref{disjointsupport} shows that
\begin{align*}
\VBp{u-v}
&=
\VNpp{u-v}+\Vinfp{u-v}\\
&\leq
\VNpp{u}+\VNpp{v}
+\Vinfp{u}+\Vinfp{v}\\
&=
\VBp{u}+\VBp{v}=2.
\end{align*}
Therefore $\VB{u-v}\leq2^{1/p}$.

Next, suppose that $p=\infty$.
Since $u,v\in\SBp$, we have
$0\leq u(x),v(x)\leq1$
for every $x\in\Xn$.
It follows that
\[
|u(x)-v(x)|\leq1
\qq(x\in\Xn),
\]
which yields
$\VB{u-v}\leq1=2^{1/p}$
for $p=\infty$.

Consequently, we have
$\diam(\SBp)\leq2^{1/p}$
for every $1\leq p\leq\infty$.

Let $e_0$ be the characteristic function
defined above, and let $u_0$ be the function
on $\Xn$ such that $u_0=0$ on $\Nn$
and $u_0=1$ on $I$.
Then $e_0,u_0\in\SBp$.
Since $e_0-u_0=e_0$ on $\Nn$ and
$e_0-u_0=-u_0$ on $I$,
we obtain
\[
\VB{e_0-u_0}=
\begin{cases}
\big(\VNpp{e_0}+\Vinfp{u_0}\big)^{1/p}
&1\leq p<\infty,\\[2mm]
1&p=\infty
\end{cases}
=2^{1/p}.
\]
Hence $\diam(\SBp)\geq2^{1/p}$,
and the proof is complete.
\end{proof}

Having determined the diameter of $\SBp$
for every $1\leq p\leq\infty$,
we now restrict our attention to the case
$1\leq p<\infty$.
Our aim is to characterize the elements
of $\SBp$ vanishing on $I$
in terms of the metric structure of $\SBp$.

We define a subset, $\SzBp$, of $\SBp$ by
\[
\SzBp
=\set{v\in\SBp:v=0\q\mbox{on $I$}}.
\]
For every $j\in\Nn$, we have $e_j\in\SzBp$.

Suppose that $u\in\SBp$ is nonzero somewhere on $I$.
We expect a positive unit vector at distance $2^{1/p}$
from $u$ to vanish on $I$ and to be supported
on the isolated points where $u$ vanishes.
We first describe the set of such candidates.
For each $u\in\SBp$, define $M(u)$ by
\[
M(u)
=\set{v\in\SzBp:uv=0\q\mbox{on $\Xn$}}.
\]
We write
\[
\supp(u|_{\Nn})=\set{j\in\Nn:u(j)\neq0}.
\]

\begin{lem}\label{lem:Mu}
Let $u\in\SBp$.
Then $M(u)\neq\emptyset$ if and only if
$\supp(u|_{\Nn})\neq\Nn$.
\end{lem}

\begin{proof}
Suppose that $M(u)\neq\emptyset$.
Then there exists $v\in\SzBp$ such that
$uv=0$ on $\Xn$.
By the defining property of $\SzBp$,
we have $\VB{v}=1$ and $v=0$ on $I$.
Thus $v(k)\neq0$ for some $k\in\Nn$.
Since $uv=0$, we must have $u(k)=0$.
This implies that $k\notin\supp(u|_{\Nn})$,
which proves $\supp(u|_{\Nn})\neq\Nn$.

Conversely, suppose that $\supp(u|_{\Nn})\neq\Nn$.
Then there exists $\ell\in\Nn\setminus\supp(u|_{\Nn})$.
Thus $u(\ell)=0$.
The characteristic function $e_\ell\in\SzBp$
satisfies $ue_\ell=0$ on $\Xn$,
which yields $e_\ell\in M(u)$.
Therefore $M(u)\neq\emptyset$.
\end{proof}

\begin{lem}\label{lem:fundamentalinequality}
For each $u,v\in\SBp$, we have
\begin{equation}\label{eq:fundamentalinequality}
\VBp{u-v}\leq
2-\min\set{\Vinfp{u},\Vinfp{v}}.
\end{equation}
\end{lem}

\begin{proof}
By Lemma~\ref{disjointsupport}, we have
\begin{align*}
\VBp{u-v}
&=\VNpp{u-v}+\Vinfp{u-v}\\
&\leq\VNpp{u}+\VNpp{v}
+\max\set{\Vinfp{u},\Vinfp{v}}\\
&=2-\big(\Vinfp{u}+\Vinfp{v}\big)
+\max\set{\Vinfp{u},\Vinfp{v}}\\
&=2-\min\set{\Vinfp{u},\Vinfp{v}},
\end{align*}
where the second equality follows from $\VB{u}=\VB{v}=1$.
\end{proof}

We now compare $M(u)$ with the set defined solely by
the metric of $\SBp$. For each $u\in\SBp$, put
\[
D(u)=\set{v\in\SBp:\VB{v-u}=2^{1/p}}.
\]

\begin{lem}\label{lem:Du}
Let $u\in\SBp$.
If $u|_I\equiv0$, then $D(u)\neq\emptyset$.
If $u|_I\not\equiv0$, then
\[
D(u)\neq\emptyset
\quad\Longleftrightarrow\quad
\supp(u|_{\Nn})\neq\Nn.
\]
\end{lem}

\begin{proof}
Suppose first that $u|_I\equiv0$.
Let $v$ be the function on $\Xn$
that is zero on $\Nn$ and one on $I$.
Then $v\in\SBp$ and
\[
\VBp{v-u}
=\VNpp{u}+\Vinfp{v}=2.
\]
Thus $v\in D(u)$.

Suppose next that $u|_I\not\equiv0$.
Assume that $D(u)\neq\emptyset$ and take $v\in D(u)$.
Since $\Vinf{u}>0$, Lemma~\ref{lem:fundamentalinequality}
forces $\Vinf{v}=0$. Hence $\VNpp{v}=1$ and
\[
\VNpp{v-u}
=\VBp{v-u}-\Vinfp{u}
=2-\Vinfp{u}
=\VNpp{v}+\VNpp{u}.
\]
By Lemma~\ref{disjointsupport}, $uv=0$ on $\Nn$.
Since $v$ is nonzero at some point of $\Nn$,
we have $\supp(u|_{\Nn})\neq\Nn$.
Conversely, if $u(j)=0$ for some $j\in\Nn$, then
\[
\VBp{e_j-u}=1+\VNpp{u}+\Vinfp{u}=2,
\]
so $e_j\in D(u)$.
\end{proof}

\begin{lem}\label{diametralset}
We have $M(u)=D(u)$ for every $u\in\SBp$
with $u|_I\not\equiv0$.
If, in addition, $\supp(u|_{\Nn})\neq\Nn$,
then $D(u)$ is nonempty and compact.
\end{lem}

\begin{proof}
Let $u\in\SBp$ with $u|_I\not\equiv0$.
If $\supp(u|_{\Nn})=\Nn$,
then $M(u)=\emptyset=D(u)$
by Lemmas~\ref{lem:Mu} and \ref{lem:Du}.
We consider the case when
$\supp(u|_{\Nn})\neq\Nn$.
Then, by Lemmas~\ref{lem:Mu}
and \ref{lem:Du},
both $M(u)$ and $D(u)$ are
nonempty.
Let $v\in M(u)$.
By the defining property of $M(u)$,
we have $\VB{v}=1$,
$v=0$ on $I$ and $uv=0$ on $\Xn$.
Thus $\Vinf{v}=0$, and therefore
$\VNp{v}=\VB{v}=1$.
By Lemma~\ref{disjointsupport},
we have
\[
\VBp{u-v}
=\VNpp{u}+\VNpp{v}+\Vinfp{u}
=2.
\]
This proves $v\in D(u)$
and thus $M(u)\subseteq D(u)$.

Conversely, let $v\in D(u)$.
By definition, $\VBp{u-v}=2$.
Since $\Vinf{u}>0$,
\eqref{eq:fundamentalinequality} gives $\Vinf{v}=0$.
Consequently,
\[
\VNpp{v-u}=2-\Vinfp{u}=\VNpp{v}+\VNpp{u}.
\]
Lemma~\ref{disjointsupport} now gives $uv=0$ on $\Nn$.
Thus $v\in M(u)$ and $D(u)=M(u)$.

Restriction to $\Nn$ identifies $M(u)$ isometrically with
the set of all nonnegative vectors in $\R^n$ that have
$\ell^p$-norm one and vanish on $\supp(u|_{\Nn})$.
This set is closed and bounded in a finite-dimensional space,
hence compact.
\end{proof}

If $u|_I\not\equiv0$,
the preceding lemma shows that
$D(u)$ is either empty or consists entirely of
positive unit vectors supported on the isolated points.
If $u|_I\equiv0$, every positive unit vector supported on $I$
belongs to $D(u)$.
This freedom to choose the restriction to $I$ makes
$D(u)$ noncompact. This gives the metric characterization
we need.

\begin{lem}\label{AN}
Let $u\in\SBp$ with $D(u)\neq\emptyset$.
Then $u\in\SzBp$ if and only if
$D(u)$ is not compact.
\end{lem}

\begin{proof}
Suppose that $u\in\SzBp$.
Then $u=0$ on $I$ with
$\VNp{u}=\VB{u}=1$.
Choose a sequence $\set{L_k}_{k\in\N}$
of pairwise disjoint nonempty open intervals
contained in $I$.
For each $k\in\N$,
there exists $v_k\in C(\Xn)$ such that
\[
0\leq v_k\leq1,\qq
\Vinf{v_k}=1,\qq
v_k=0
\q\mbox{on $\Xn\setminus L_k$.}
\]
In particular, $v_k=0$ on $\Nn$,
and $v_k\in\SBp$.
It follows from the preceding properties
of $u,v_k$ that
\[
\VBp{v_k-u}
=\VNpp{u}+\Vinfp{v_k}
=2
\]
for every $k\in\N$.
By the defining property of $D(u)$,
we conclude that $v_k\in D(u)$
for every $k\in\N$.
On the other hand,
for every $k\neq\ell$,
\[
\VB{v_k-v_\ell}
=\Vinf{v_k-v_\ell}
=1,
\]
since $L_k\cap L_\ell=\emptyset$.
Thus $D(u)$ contains a sequence
with no convergent subsequence,
and hence $D(u)$ is not compact.

Conversely, suppose that $u\notin\SzBp$.
Then $u|_I\not\equiv0$ by definition.
Since $D(u)\neq\emptyset$,
Lemma~\ref{lem:Du} shows that
$\supp(u|_{\Nn})\neq\Nn$.
By Lemma~\ref{diametralset}, $D(u)$ is nonempty and compact.
\end{proof}

For the characteristic functions
$e_j\in\SzBp$,
we put
\[
\Vn=\set{e_j\in\SzBp:j\in\Nn}.
\]
We will show that $\Vn$ is the unique
$n$-point subset of $\SzBp$
whose distinct elements are mutually separated
by the distance $2^{1/p}$.
In the rest of the paper, we denote by
$\sharp P$ the cardinality of a set $P$.

\begin{lem}\label{vertices}
Let $Q$ be a subset of $\SzBp$
such that
\[
\VBp{u-v}=2
\qq(u,v\in Q,\,u\neq v).
\]
Then $\sharp Q\leq\sharp V=n$.
Moreover, $\sharp Q=n$
if and only if $Q=\Vn$.
\end{lem}

\begin{proof}
For every $u\in Q$, we have $u|_I\equiv0$ and $\VNp{u}=1$.
In particular, $\supp(u|_{\Nn})$ is nonempty.
For distinct $u,v\in Q$,
\[
\VNpp{u-v}=\VBp{u-v}=2=\VNpp{u}+\VNpp{v}.
\]
By Lemma~\ref{disjointsupport}, the supports on $\Nn$
are pairwise disjoint. Since $\Nn$ has $n$ points,
there are at most $n$ such supports, and hence $\sharp Q\leq n$.
If $\sharp Q=n$, each support is a singleton and their union
is $\Nn$. A nonnegative unit vector supported on $\{j\}$
is necessarily $e_j$. Thus $Q=\Vn$.
The converse follows from $\sharp\Vn=n$.
\end{proof}

\section{Preservation of the finite-dimensional structure}\label{sec:preservation}

Let $I_i$ and $t_i$ $(i=1,2)$ be as in Theorem~\ref{maintheorem}.
From now until the end of
Subsection~\ref{sec:extend}, let
$T\colon\SPCmqIo\to\SPCkrIt$ be a surjective isometry,
where $m,k\in\N$ and $q,r\in[1,\infty]$.
Put
\[
\Ao=\CmqIo,\qq
\At=\CkrIt
\]
with norms $\VAo{\cdot}$ and
$\VAt{\cdot}$, respectively.
Thus $T$ is a surjective isometry from $\SAop$ onto $\SAtp$.
Put
\[
\Nm=\set{0,\dots,m-1},\q
\Nk=\set{0,\dots,k-1},\q
\Xo=\Nm\sqcup\Io,\q
\Xt=\Nk\sqcup\It.
\]
Let $\Bo$ and $\Bt$ denote $C(\Xo)$ and $C(\Xt)$
equipped with the norms $\VBo{\cdot}$ and $\VBt{\cdot}$,
respectively.
These norms are defined by \eqref{eq:Vp}
with $(n,p)=(m,q)$ for $\Bo$ and $(n,p)=(k,r)$ for $\Bt$.

We use the same notation as in the preceding
sections for the positive cones and
the corresponding unit spheres.
For $i=1,2$, let $\Ji\colon\Ai\to\Bi$
be the complex-linear isometric order
isomorphism given by Lemma~\ref{JNinverse}.
Put $J_i^+=J_i|_{\SAip}$.

We define
$\del\colon\SBop\to\SBtp$ by
\begin{equation}\label{eq:del}
\del=
\Jtp\circ T\circ\big(\Jop\big)^{-1}.
\end{equation}
Since $T\colon\SAop\to\SAtp$ is a
surjective isometry, so is $\del$.
\[
\begin{CD}
\SAop@>{T}>>\SAtp\\
@V{\Jop}VV@VV{\Jtp}V\\
\SBop@>>{\del}>\SBtp
\end{CD}
\]
To determine the structure of $T$,
we study that of $\del$.

\begin{lem}\label{lem:q=r}
We have $q=r$.
\end{lem}

\begin{proof}
Since $\del$ is a surjective isometry, Lemma~\ref{diam} gives
\[
2^{1/q}=\diam(\SBop)=\diam(\SBtp)=2^{1/r}.
\]
The function $p\mapsto 2^{1/p}$ is strictly decreasing
on $[1,\infty]$ under the convention $1/\infty=0$.
Thus $q=r$.
\end{proof}

For the rest of this section and in Subsection~\ref{sec:finite},
assume that $q=r<\infty$.
For $i=1,2$, let $\SzBip$, $D_i(u)$ and $V_i$ denote
the counterparts of $\SzBp$, $D(u)$ and $V$ in
Section~\ref{sec:geometry} for $\Bi$.
We first transfer the characterization in Lemma~\ref{AN}
from $\SBop$ to $\SBtp$.

\begin{lem}\label{deltaimage}
For each $u\in\SBop$,
$\del(\Do(u))=\Dt(\del(u))$.
\end{lem}

\begin{proof}
Fix $u\in\SBop$. For each $v\in\SBop$ we have
\[
\begin{aligned}
v\in\Do(u)
&\iff \VBo{v-u}=2^{1/q}\\
&\iff \VBt{\del(v)-\del(u)}=2^{1/r}\\
&\iff \del(v)\in\Dt(\del(u)),
\end{aligned}
\]
where we have used $q=r$ by Lemma~\ref{lem:q=r}.
Since $\del$ is onto, $\Do(u)$ is empty if and only if
$\Dt(\del(u))$ is empty. In that case both sides are empty.
Otherwise the same equivalences show that $\del$ maps
$\Do(u)$ onto $\Dt(\del(u))$.
\end{proof}

\begin{lem}\label{deltaAN}
$\del(\SzBop)=\SzBtp$.
\end{lem}

\begin{proof}
Let $u\in\SBop$. By Lemma~\ref{deltaimage}, $\Do(u)$
and $\Dt(\del(u))$ are either both empty or both nonempty.
In the first case, Lemma~\ref{lem:Du} gives
$u\notin\SzBop$ and $\del(u)\notin\SzBtp$.
In the second case, $\del$ restricts to a homeomorphism
from $\Do(u)$ onto $\Dt(\del(u))$.
Hence, by Lemma~\ref{AN}, we have
\begin{align*}
u\in\SzBop
&\iff \Do(u)\text{ is not compact}\\
&\iff \Dt(\del(u))\text{ is not compact}\\
&\iff \del(u)\in\SzBtp.
\end{align*}
Thus $u\in\SzBop$ if and only if
$\del(u)\in\SzBtp$ in both cases.
Since $\del$ is surjective, we obtain
$\del(\SzBop)=\SzBtp$.
\end{proof}

We next show that $\del$ maps the characteristic functions
of singletons in $\Nm$ onto those of singletons in $\Nk$.
This will also show that the orders of differentiation agree.

\begin{lem}\label{VN}
$\del(\Vo)=\Vt$ and $m=k$.
\end{lem}

\begin{proof}
By Lemma~\ref{deltaAN}, $\del(\Vo)\subseteq\SzBtp$.
Distinct members of $\del(\Vo)$ are at distance $2^{1/q}=2^{1/r}$.
Lemma~\ref{vertices} applied in $\Bt$ gives
$m=\sharp\del(\Vo)\leq\sharp\Vt=k$.
Likewise, $\deli(\Vt)\subseteq\SzBop$ has $k$ members
at pairwise distance $2^{1/q}$, so $k\leq m$.
Thus $m=k$, and the equality case of Lemma~\ref{vertices}
in $\Bt$ gives $\del(\Vo)=\Vt$.
\end{proof}

We now have $m=k$ and hence $\Nm=\Nk$.
For $j\in\Nm$ we use the same symbol $e_j$ for
the characteristic function of $\{j\}$ on either $\Xo$ or $\Xt$.
We choose the direction of the permutation so that
the value of $\del(u)$ at $j$ will be the value of $u$ at $\si(j)$.

\begin{lem}\label{sigma}
There exists a permutation
$\si\colon\Nm\to\Nm$ such that
\[
\del(e_{\si(j)})=e_j
\qq(j\in\Nm).
\]
\end{lem}

\begin{proof}
By Lemma~\ref{VN}, $\deli$ maps $\Vt$ bijectively onto $\Vo$.
For each $j\in\Nm$, there is a unique $\ell\in\Nm$
with $\deli(e_j)=e_\ell$. The assignment $\si(j)=\ell$
is a permutation and has the stated property.
\end{proof}

Let $\vp(t)=(1-t)^q+1-t^q$
for $t\in[0,1]$.
Then
\[
\vp'(t)
=-q\bigl((1-t)^{q-1}+t^{q-1}\bigr)
<0
\qq(t\in(0,1)).
\]
Thus $\vp$ is a strictly decreasing function
from $[0,1]$ onto $[0,2]$.
The next lemma uses the injectivity of $\vp$ to recover
the values of $\del(u)$ at the isolated points
from its distances to the functions $e_j$.

\begin{lem}\label{atomiccoordinates}
For every $u\in\SBop$, we have
\[
\del(u)(j)=u(\si(j))
\qq(j\in\Nm).
\]
\end{lem}

\begin{proof}
Let $u\in\SBop$ and $\ell\in\Nm$.
Then $\VNqq{u}+\Vinfq{u}=1$.
We have
\begin{align*}
\VBoq{u-e_{\ell}}
&=
\VNqq{u-e_{\ell}}+\Vinfq{u}
=|u(\ell)-1|^q+\sum_{j\in\Nm\setminus\set{\ell}}u(j)^q
+\Vinfq{u}\\
&=
(1-u(\ell))^q+\sum_{j\in\Nm}u(j)^q
-u(\ell)^q+\Vinfq{u}\\
&=
(1-u(\ell))^q+1-u(\ell)^q
=\vp\big(u(\ell)\big).
\end{align*}
Let $j\in\Nm$.
Applying the same formula in $\Bt$ to $\del(u)$ gives
\[
\VBt{\del(u)-e_j}^q
=\vp\big(\del(u)(j)\big).
\]
By Lemma~\ref{sigma},
$\del(e_{\si(j)})=e_j$.
Since $\del$ is an isometry, we obtain
\[
\vp\big(\del(u)(j)\big)
=\VBt{\del(u)-e_j}^q
=\VBoq{u-e_{\si(j)}}
=\vp\big(u(\si(j))\big).
\]
Since $\vp$ is injective,
we conclude that
$\del(u)(j)=u(\si(j))$.
\end{proof}

The values of $\del(u)$ at the isolated points are now known.
We next use this information to recover its restriction
to the interval.

\section{Representation of \texorpdfstring{$\del$}{Delta}}

\subsection{The case \texorpdfstring{$1\leq q<\infty$}{of finite exponents}}\label{sec:finite}

For $m\geq2$, a nonnegative continuous function on $\Io$
of supremum norm less than one
can occur as the restriction of several elements of $\SBop$.
To define a map on restrictions, we must show that
$\del(u)|_{\It}$ depends only on $u|_{\Io}$.
By Lemma~\ref{atomiccoordinates}, the contributions of the
isolated points to the $q$th powers of the distances
before and after applying $\del$ agree and hence cancel.

\begin{lem}\label{independent}
Let $u_1,u_2\in\SBop$.
Then
\[
\VIt{\del(u_1)-\del(u_2)}
=\VIo{u_1-u_2}.
\]
In particular, if $u_1=u_2$ on $\Io$,
then $\del(u_1)=\del(u_2)$ on $\It$.
\end{lem}

\begin{proof}
Let $u_1,u_2\in\SBop$.
By Lemma~\ref{atomiccoordinates},
we obtain $\del(u_i)(j)=u_i(\si(j))$
for $i=1,2$ and $j\in\Nm$.
By the defining property of $\VNq{\cdot}$,
\[
\VNqq{\del(u_1)-\del(u_2)}
=\sum_{j\in\Nm}|u_1(\si(j))-u_2(\si(j))|^q
=\VNqq{u_1-u_2}.
\]
On the other hand, since $\del$ is an isometry,
\[
\VNqq{\del(u_1)-\del(u_2)}
+\VIt{\del(u_1)-\del(u_2)}^q
=\VNqq{u_1-u_2}+\VIo{u_1-u_2}^q.
\]
Combining this with the preceding equality
gives $\VIt{\del(u_1)-\del(u_2)}
=\VIo{u_1-u_2}$.
This proves that $\del(u_1)=\del(u_2)$ on $\It$
if $u_1=u_2$ on $\Io$.
\end{proof}

For $i=1,2$, we equip the set of restrictions
\[
\SBipIi=\set{u|_{\Ii}:u\in\SBip}
\]
with the supremum metric on $\Ii$.
Define $\Phi\colon\SBopIo\to\SBtpIt$ by
\[
\Phi(u|_{\Io})=\del(u)|_{\It}
\qq(u\in\SBop).
\]
By Lemma~\ref{independent},
$\Phi$ is a well-defined map.

We next establish the following properties of $\Phi$.

\begin{lem}\label{lem:Phi}
The map $\Phi\colon\SBopIo\to\SBtpIt$
is a surjective isometry
with $\Phi(0)=0$.
\end{lem}

\begin{proof}
We first show that $\Phi$ is surjective.
Let $w\in\SBtp$.
Since $\del\colon\SBop\to\SBtp$ is surjective,
there exists $u\in\SBop$
such that $\del(u)=w$.
By the defining property of $\Phi$,
we obtain
$\Phi(u|_{\Io})=\del(u)|_{\It}=w|_{\It}$.
Since $w\in\SBtp$ was arbitrary,
we conclude that $\Phi$ is surjective.
By Lemma~\ref{independent},
$\Phi$ is an isometry.

Since $e_0\in\SzBop$, Lemma~\ref{deltaAN} gives
$\del(e_0)\in\SzBtp$. Thus
$\Phi(0)=\Phi(e_0|_{\Io})=\del(e_0)|_{\It}=0$.
\end{proof}

For $i=1,2$, let $\CZRIi$ be
the real subspace of $C(\Ii)$
consisting of all real-valued functions,
equipped with the supremum norm
$\VIi{\cdot}$.
We denote its positive cone by
\[
C(\Ii)^+=\set{u\in\CZRIi:u\geq0}.
\]

To apply Mankiewicz's theorem
(see~\cite[Theorem~5]{mankiewicz})
to $\Phi$,
we first show that $\SBipIi$
is a convex body in $\CZRIi$.
A subset of a Banach space
is called a \textit{convex body}
if it is a closed convex set
with nonempty interior.

\begin{lem}\label{lem:body}
For each $i\in\set{1,2}$, the set $\SBipIi$ is the positive
closed unit ball of $\CZRIi$. In particular, it is a convex
body in $\CZRIi$.
\end{lem}

\begin{proof}
Fix $i\in\set{1,2}$.
We first identify $\SBipIi$ with
the positive closed unit ball,
$U(\CZRPIi)=\set{u\in\CZRIi:u\geq0,\,\VIi{u}\leq1}$,
of $\CZRIi$.
Since $\Nm=\Nk$ and $q=r$, the definition of the norm on $\Bi$ gives
$\VIi{u}^q\leq\VNqq{u}+\VIi{u}^q=1$
for every $u\in\SBip$.
Therefore $\SBipIi\subseteq U(\CZRPIi)$.

Conversely, let $u\in U(\CZRPIi)$.
Then $\VIi{u}\leq1$.
Put
\[
a=(1-\VIi{u}^q)^{1/q}.
\]
Thus $a\geq0$ with $a^q+\VIi{u}^q=1$.
Let $v$ be the function on $\X_i$ with
$v=ae_0$ on $\Nm$ and $v=u$ on $\Ii$.
Then $v\in\Bi^+$ with
\[
\VBi{v}^q
=\VNqq{ae_0}+\VIi{u}^q
=a^q+\VIi{u}^q=1.
\]
Thus $v\in\SBip$, and hence
$u=v|_{\Ii}\in\SBipIi$.
Therefore $U(\CZRPIi)\subseteq\SBipIi$,
proving $\SBipIi=U(\CZRPIi)$.
In particular, $\SBipIi$ is closed and convex.

Put $b=1/2$ and
let $\one_i$ be the constant function one
on $\Ii$.
For every $u\in\CZRIi$ with
$\VIi{u-b\one_i}<1/4$,
we have
\[
1/4<u(t)<3/4
\qq(t\in\Ii).
\]
Hence $u\in U(\CZRPIi)=\SBipIi$.
This shows that $b\one_i$ is an interior
point of $\SBipIi$.
Consequently, $\SBipIi$ is a convex body
in $\CZRIi$.
\end{proof}

We can now apply Mankiewicz's theorem to $\Phi$
and use the real Banach--Stone theorem to recover the homeomorphism
between the intervals.

\begin{lem} \label{lem:finite}
There exists a homeomorphism
$\phi\colon\Xt\to\Xo$ such that
\[
\del(u)=u\circ\phi
\]
for all $u\in\SBop$.
\end{lem}

\begin{proof}
By Lemmas~\ref{lem:Phi} and \ref{lem:body},
$\Phi$ is a surjective isometry between
convex bodies $\SBopIo$ and $\SBtpIt$
with $\Phi(0)=0$.
Applying \cite[Theorem~5]{mankiewicz},
we obtain a surjective affine isometry
$\tPhi\colon\CZRIo\to\CZRIt$
extending $\Phi$.
Since $\Phi(0)=0$,
the map $\tPhi$ is real-linear.
The real Banach--Stone theorem guarantees
the existence of a continuous function
$\gamma\colon\It\to\set{-1,1}$
and a homeomorphism
$\tau\colon\It\to\Io$ such that
\[
\tPhi(f)(t)=\gamma(t)f(\tau(t))
\]
for all $f\in\CZRIo$ and $t\in\It$.
Let $\one$ be the constant function
one on $\Io$.
Since $\one\in\SBopIo$ and $\tPhi=\Phi$ on $\SBopIo$,
$\tPhi(\one)\geq0$.
Thus $\gamma(t)\geq0$
for every $t\in\It$,
which shows that
$\gamma=1$ on $\It$.
Therefore $\tPhi(f)=f\circ\tau$
for all $f\in\CZRIo$.
By restricting this equality to $\SBopIo$,
we obtain
$\Phi(u|_{\Io})=(u|_{\Io})\circ\tau$
for all $u\in\SBop$.

Let $\si$ be as in
Lemma~\ref{sigma}.
Define $\phi\colon\Xt\to\Xo$ by
\[
\phi(x)=
\begin{cases}
\si(x)&x\in\Nm,\\
\tau(x)&x\in\It.
\end{cases}
\]
Since $\si$ is a permutation of $\Nm$
and $\tau$ is a homeomorphism from $\It$ onto $\Io$,
the definition of the disjoint union topology
shows that $\phi$ is a homeomorphism.
Let $u\in\SBop$.
By Lemma~\ref{atomiccoordinates},
\[
\del(u)|_{\Nm}
=u\circ\si
=(u\circ\phi)|_{\Nm}.
\]
By the definition of $\Phi$ and the representation just obtained,
\[
\del(u)|_{\It}
=\Phi(u|_{\Io})
=(u|_{\Io})\circ\tau
=(u\circ\phi)|_{\It}.
\]
Therefore we conclude that
$\del(u)=u\circ\phi$
on $\Nm\sqcup\It=\Xt$.
\end{proof}

This completes the characterization of $\del$
in the case of finite exponents.

\subsection{The case \texorpdfstring{$q=\infty$}{of the supremum norm}}

We now assume $q=r=\infty$.
By \eqref{eq:Vp},
both $\Bo$ and $\Bt$ are equipped
with the supremum norms
on $\Xo$ and $\Xt$, respectively.
Thus $\Bi=C(\X_i)$ and
$\SBip=\set{u\in C(\X_i):u\geq0,\,\VBi{u}=1}$
is the positive unit sphere of $C(\X_i)$,
for $i=1,2$.
Our aim is to obtain
a representation of
the surjective isometry $\del$
analogous to that in the case
$1\leq q<\infty$.

\begin{lem}\label{lem:infty}
There exists a homeomorphism
$\phi\colon\Xt\to\Xo$ such that
\[
\del(u)=u\circ\phi
\]
for all $u\in\SBop$.
\end{lem}

\begin{proof}
Since $\Xo$ and $\Xt$ are compact Hausdorff spaces
and the norms are the supremum norms, we can apply
\cite[Theorem~15]{leun} to $\del$ (see also \cite{ezum}).
There exists a homeomorphism
$\phi\colon\Xt\to\Xo$ such that
$\del(u)=u\circ\phi$
for every $u\in\SBop$.
\end{proof}

\subsection{A unified representation}

We combine the two cases by observing that
a homeomorphism must carry the isolated points of $\Xt$
onto those of $\Xo$.

\begin{lem}\label{representation}
We have $m=k$.
Moreover, there exists a homeomorphism
$\phi\colon\Xt\to\Xo$ such that
$\si=\phi|_{\Nm}$ is a permutation of $\Nm$
and $\tau=\phi|_{\It}$ is a homeomorphism
from $\It$ onto $\Io$.
Furthermore,
\[
\del(u)(x)
=u(\phi(x))=
\begin{cases}
u(\si(x))&x\in\Nm,\\
u(\tau(x))&x\in\It
\end{cases}
\]
for all $u\in\SBop$ and $x\in\Xt$.
\end{lem}

\begin{proof}
By Lemma~\ref{lem:finite} for finite $q$ and Lemma~\ref{lem:infty}
for $q=\infty$, there exists a homeomorphism
$\phi\colon\Xt\to\Xo$ such that
$\del(u)=u\circ\phi$ for all $u\in\SBop$.
Since $\phi$ preserves isolated points,
we have $\phi(\Nk)=\Nm$.
In particular,
\[
k=\sharp\Nk
=\sharp\phi(\Nk)
=\sharp\Nm=m.
\]
Thus $\Nk=\Nm$.
Then we have $\phi(\Nm)=\Nm$.
Since $\phi$ is bijective,
we also have
$\phi(\It)=\phi(\Xt\setminus\Nm)=\Xo\setminus\Nm=\Io$.
Put
\[
\si=\phi|_{\Nm},\qq
\tau=\phi|_{\It}.
\]
Then $\si$ is a permutation of $\Nm$
and $\tau$ is a homeomorphism
from $\It$ onto $\Io$.

The desired representation of $\del$ follows from
$\del(u)=u\circ\phi$.
\end{proof}

This completes the characterization
of $\del$ for every $1\leq q\leq\infty$.
In the next section, we use this representation
to complete the proof of the main theorem.

\section{Proof of the main theorem and applications}
\subsection{Proof of the main theorem}\label{sec:extend}

In the previous section, we obtained
a representation of the surjective isometry
$\del:\SBop\to\SBtp$.
In this section, we use this representation
to construct a surjective complex-linear
isometric order isomorphism extending $T$,
and thereby complete the proof
of Theorem~\ref{maintheorem}.

Whenever $q=r$ and $m=k$, any homeomorphism
$\phi\colon\Xt\to\Xo$ gives rise to an isometric order isomorphism.
Define the map
$\Gam\colon\Bo\to\Bt$ by
\begin{equation}\label{eq:Gam}
\Gam(u)=u\circ\phi
\qq(u\in\Bo).
\end{equation}
Since $\phi$ is a homeomorphism,
$\Gam$ is a complex-linear bijection
with inverse given by
$\Gam^{-1}(v)=v\circ\phi^{-1}$.
Moreover, $\Gam(u)\geq0$ if and only if $u\geq0$.
Thus $\Gam$ is an order isomorphism.

Since $\phi$ maps $\Nk$ onto $\Nm$
and $\It$ onto $\Io$,
and since $q=r$ and $m=k$,
the definition of the norms on $\Bo$ and $\Bt$
shows that $\Gam$ is an isometry.
Consequently, $\Gam$ is a surjective
complex-linear isometric order isomorphism
with $\Gam(\SBop)=\SBtp$.

We are now ready to prove the main theorem.

\begin{proof}[\textbf{Proof of Theorem~\ref{maintheorem}}]
Recall that $\Ao=\CmqIo$ and $\At=\CkrIt$.
By Lemmas~\ref{lem:q=r} and \ref{representation},
we have $q=r$ and $m=k$.

Let $\phi$, $\si$ and $\tau$ be as in
Lemma~\ref{representation}.
For this $\phi$, let $\Gam$ be the map
defined by \eqref{eq:Gam}.
We define $\TT\colon\Ao\to\At$ by
\[
\TT=\Jti\circ\Gam\circ\Jo.
\]
Since $\Jo$, $\Jt$ and $\Gam$
are complex-linear isometric order isomorphisms,
so is $\TT$.
\[
\begin{CD}
\Ao@>{\TT}>>\At\\
@V{\Jo}VV@VV{\Jt}V\\
\Bo@>>{\Gam}>\Bt
\end{CD}
\]
By Lemma~\ref{representation}
and the defining property of $\Gam$,
we have $\Gam=\del$ on $\SBop$.
This shows that
\[
\Jt\circ\TT
=\Gam\circ\Jo
=\del\circ\Jo
\qq\mbox{on $\SAop$.}
\]
Thus, by \eqref{eq:del},
we obtain
\[
\TT=\Jti\circ\del\circ\Jo=T
\qq\mbox{on $\SAop$.}
\]
Therefore $\TT$ is an extension of $T$.

We now derive the explicit formula
for $\TT$.
Let $f\in\Ao$.
By the definitions of $\Jo$ and $\Gam$,
we obtain
\[
\Gam(\Jo(f))(x)
=\Jo(f)(\phi(x))=
\begin{cases}
f^{(\si(j))}(t_1)
&x=j\in\Nm,\\[1mm]
f^{(m)}(\tau(x))
&x\in\It.
\end{cases}
\]
Hence, by Lemma~\ref{JNinverse},
\begin{align*}
\TT(f)(t)
&=
\Jti\bigl(\Gam(\Jo(f))\bigr)(t)\\
&=
\sum_{j=0}^{m-1}
\frac{f^{(\si(j))}(t_1)}{j!}\,(t-t_2)^j
+\int_{t_2}^t
\frac{(t-s)^{m-1}}{(m-1)!}\,
f^{(m)}(\tau(s))\,ds
\end{align*}
for all $t\in\It$.

For uniqueness,
let $\widetilde{T}_0\colon\Ao\to\At$
be another complex-linear
isometric order isomorphism
extending $T$.
Then $\widetilde{T}_0=T=\TT$ on
$\SAop$.
For every nonzero $f\in\Aop$,
we have
\[
\widetilde{T}_0(f)
=\VAo{f}\,\widetilde{T}_0\left(\frac{f}{\VAo{f}}\right)
=\VAo{f}\,\TT\left(\frac{f}{\VAo{f}}\right)
=\TT(f).
\]
Since the complex linear span of $\Aop$
coincides with $\Ao$,
we conclude by complex linearity that
$\widetilde{T}_0=\TT$ on $\Ao$.
\end{proof}

\begin{rem}
In Theorem~\ref{maintheorem},
the base points $t_i\in I_i$ $(i=1,2)$
are arbitrary and need not be endpoints.
The structural form of the extension theorem
is independent of the choice of these points.
However, its explicit formula depends on
the chosen base points,
since both the norm and the positive cone
are defined in terms of the derivatives
at these points together with
the highest-order derivative.
\end{rem}

\subsection{Surjective isometries and
phase-isometries on positive unit spheres}

We retain the notation of Section~\ref{sec:preservation}
but no longer assume the existence of a surjective isometry
between $\SAop$ and $\SAtp$.
Ezumi, Lin and Miura \cite{ezum} characterized surjective
phase-isometries between positive unit spheres of $C_0(K)$-spaces,
where $K$ is a locally compact Hausdorff space.
We consider a family of related conditions on the spaces
studied here.

\begin{defn}
Let $L\subseteq E$ and $M\subseteq F$
be subsets of complex normed spaces
$E$ and $F$, respectively.
Let $G$ be a subset of
$\T=\set{\zeta\in\C:|\zeta|=1}$ containing $1$.
A map $P\colon L\to M$ is called a
\textit{$G$-phase-isometry} if
\[
\set{\norm{x-\alpha y}_E:\alpha\in G}
=
\set{\norm{P(x)-\alpha P(y)}_F:\alpha\in G}
\]
for all $x,y\in L$.

We call $P$ a \textit{min-$G$-phase-isometry} if
\[
\inf_{\alpha\in G}\norm{x-\alpha y}_E
=\inf_{\alpha\in G}\norm{P(x)-\alpha P(y)}_F
\]
for all $x,y\in L$.
\end{defn}

We use infima because $G$ need not be closed.
For example, let $\zeta_0\in\T$ with $\zeta_0\neq1$
and put $G=\T\setminus\{\zeta_0\}$.
Then $\inf_{\alpha\in G}|\zeta_0-\alpha|=0$
but this infimum is not attained.
For $G=\{-1,1\}$, the two notions reduce to phase-isometry
and min-phase-isometry, respectively
(see \cite{ezum,tanzhang}).
For $G=\T$, we call a $G$-phase-isometry
a \textit{complex phase-isometry}.
Another example is
\[
G=\T_n
=\big\{\alpha\in\T:\alpha^n=1\big\}
\qq(n\in\N,\,n\geq2).
\]
For maps between the positive cones considered here, both infima
in the definition of a min-$G$-phase-isometry are attained
at $\alpha=1$. This follows from pointwise positivity
after applying $\Ji$.

\begin{lem}\label{phase-minimum}
Let $G\subseteq\T$ with $1\in G$.
For every $f,g\in\Aip$
with $i\in\set{1,2}$, we have
\[
\VAi{f-g}
=\min_{\alpha\in G}\VAi{f-\alpha g}.
\]
\end{lem}

\begin{proof}
Let $u=\Ji(f)$ and $v=\Ji(g)$.
Since $\Ji$ is an order isomorphism,
we have $u,v\in\Bip$.
Let $\alpha\in G$ and $x\in\X_i$.
Since $\Re\,\alpha\leq1$,
we obtain
\begin{align*}
|u(x)-\alpha v(x)|^2
&=u(x)^2+v(x)^2
-2u(x)v(x)\Re\,\alpha\\
&\geq |u(x)-v(x)|^2.
\end{align*}
By the definition of the norm on $\Bi$,
we have $\VBi{u-v}\leq\VBi{u-\alpha v}$.
Since $\Ji$ is a complex-linear isometry,
it follows that
$\VAi{f-g}\leq\VAi{f-\alpha g}$
for every $\alpha\in G$.
Since $1\in G$, we conclude that
$\VAi{f-g}
=\min_{\alpha\in G}\VAi{f-\alpha g}$.
\end{proof}

We can now characterize the pairs of spaces that admit
these maps and identify the maps themselves.

\begin{thm}\label{thm:equivalence}
Let $\Ao=\CmqIo$ and $\At=\CkrIt$, where $m,k\in\N$,
$q,r\in[1,\infty]$, and the intervals and base points
are as in Theorem~\ref{maintheorem}.
The following statements are equivalent.
\begin{enumerate}
\item[(a)]
There exists a surjective isometry
$P\colon\SAop\to\SAtp$.

\item[(b)]
$(m,q)=(k,r)$.

\item[(c)]
There exists a complex-linear
isometric order isomorphism
$\TT\colon\Ao\to\At$.

\item[(d)]
There exists a surjection $P\colon\SAop\to\SAtp$
that is a $G$-phase-isometry for every
$G\subseteq\T$ containing $1$.

\item[(e)]
There exists a surjective
$G_0$-phase-isometry
$P\colon\SAop\to\SAtp$
for some $G_0\subseteq\T$
with $1\in G_0$.

\item[(f)]
There exists a surjective
min-$G_0$-phase-isometry
$P\colon\SAop\to\SAtp$
for some $G_0\subseteq\T$ with $1\in G_0$.
\end{enumerate}
Moreover, the classes of maps $P$ in \textup{(a)}, \textup{(d)},
\textup{(e)} and \textup{(f)} coincide.
Each of these maps extends
uniquely to a complex-linear isometric order isomorphism
of the form given in Theorem~\ref{maintheorem}.
\end{thm}

\begin{proof}
(a)\,$\Rightarrow$\,(b).
This follows from Theorem~\ref{maintheorem}.

(b)\,$\Rightarrow$\,(c).
Suppose that $m=k$ and $q=r$. Then $\Nm=\Nk$.
Since $\Io$ and $\It$ are
nondegenerate compact intervals,
there exists a homeomorphism
$\tau\colon\It\to\Io$.
Define $\phi\colon\Xt\to\Xo$ by
\[
\phi(x)=
\begin{cases}
x&x\in\Nm,\\
\tau(x)&x\in\It.
\end{cases}
\]
Then $\phi$ is a homeomorphism.
For $i=1,2$, let $\Ji\colon\Ai\to\Bi$
be the complex-linear isometric
order isomorphism given by
Lemma~\ref{JNinverse}.
Let $\Gam\colon\Bo\to\Bt$
be the map
defined in \eqref{eq:Gam}.
Then $\Gam$ is a complex-linear
isometric order isomorphism.
Consequently,
$\TT\colon\Ao\to\At$,
defined by
$\TT=J_2^{-1}\circ\Gam\circ J_1$,
is a complex-linear isometric
order isomorphism.

(c)\,$\Rightarrow$\,(d).
Put $P=\TT|_{\SAop}$. Since $\TT$ maps $\Aop$ onto $\Atp$
and preserves norms, $P$ maps $\SAop$ onto $\SAtp$.
Since $\TT$ is a complex-linear isometry,
\[
\VAt{P(f)-\alpha P(g)}
=\VAt{\TT(f-\alpha g)}
=\VAo{f-\alpha g}
\]
for all $f,g\in\SAop$ and $\alpha\in\T$.
Therefore $P$ is a surjective $G$-phase-isometry
for every $G\subseteq\T$ with $1\in G$.

(d)\,$\Rightarrow$\,(e)\,$\Rightarrow$\,(f).
For \textup{(d)}\,$\Rightarrow$\,\textup{(e)}, take $G_0=\T$.
For the set $G_0$ in \textup{(e)}, equality of the two sets of
norms implies equality of their infima, giving \textup{(f)}.

(f)\,$\Rightarrow$\,(a).
Let $P$ be a surjective min-$G_0$-phase-isometry
for some $G_0\subseteq\T$ with $1\in G_0$.
By Lemma~\ref{phase-minimum},
\begin{align*}
\VAt{P(f)-P(g)}
&=
\inf_{\alpha\in G_0}\VAt{P(f)-\alpha P(g)}\\
&=
\inf_{\alpha\in G_0}\VAo{f-\alpha g}
=\VAo{f-g}
\end{align*}
for every $f,g\in\SAop$.
Thus $P$ is a surjective isometry.

It remains to show that the classes of maps
in \textup{(a)}, \textup{(d)}, \textup{(e)}
and \textup{(f)} coincide.
The preceding arguments show that every surjection $P$
as in \textup{(d)}, \textup{(e)} or \textup{(f)}
is an isometry.
Conversely, every surjective isometry $P$
extends uniquely to a complex-linear
isometric order isomorphism
by Theorem~\ref{maintheorem}.
Applying the argument in
\textup{(c)}\,$\Rightarrow$\,\textup{(d)}
to this extension, we conclude that
$P$ is a $G$-phase-isometry
for every $G\subseteq\T$ with $1\in G$.
This completes the proof.
\end{proof}

\end{document}